\pdfoutput=1
\documentclass[11pt]{amsart}
\usepackage{amssymb,mathtools}
\usepackage{xcolor}
\usepackage[colorlinks=true,linkcolor=blue!50!black,citecolor=blue!50!black,urlcolor=blue!50!black]{hyperref}
\usepackage{enumitem}
\setlist[enumerate]{label=\textup{(\alph*)}, leftmargin=2.2em}

\newtheorem{theorem}{Theorem}[section]
\newtheorem{lemma}[theorem]{Lemma}
\newtheorem{proposition}[theorem]{Proposition}
\newtheorem{corollary}[theorem]{Corollary}
\theoremstyle{definition}

\theoremstyle{remark}
\newtheorem*{remark*}{Remark}
\newtheorem{question}[theorem]{Question}

\numberwithin{equation}{section}
\newcommand{\D}{\mathbb{D}}
\newcommand{\C}{\mathbb{C}}
\newcommand{\N}{\mathbb{N}}
\newcommand{\Z}{\mathbb{Z}}
\newcommand{\cH}{\mathcal{H}}
\newcommand{\cW}{\mathcal{W}}
\newcommand{\cV}{\mathcal{V}}
\newcommand{\cP}{\mathcal{P}}
\newcommand{\cR}{\mathcal{R}}
\newcommand{\Hl}{\mathcal{H}_\lambda}
\newcommand{\ip}[2]{\langle #1, #2\rangle}
\newcommand{\Res}{\operatorname*{Res}}
\newcommand{\spn}{\operatorname{span}}
\newcommand{\ran}{\operatorname{ran}}

\hypersetup{pdftitle={Rigidity of Blaschke multipliers},pdfauthor={Sushant Pokhriyal}}
\begin{document}

\title[Rigidity of Blaschke multipliers]{Rigidity of Blaschke multipliers}

\author{Sushant Pokhriyal}
\email{sushant.pokhriyal@jklu.edu.in}
\address{JK Lakshmipat University, Jaipur 302026, India}


\begin{abstract}
For $\lambda>0$ let $\Hl$ be the Hilbert space of analytic functions on the unit disc with reproducing kernel $(1-\bar w z)^{-\lambda}$; this scale contains the Hardy space ($\lambda=1$), the weighted Bergman spaces ($\lambda>1$) and Dirichlet-type spaces ($0<\lambda<1$). Let $B$ be a finite Blaschke product of degree $r$ and $\cW=\Hl\ominus B\Hl$. We prove that for $\lambda\neq1$ the kernel condition $M_B^*M_B\cW\subseteq\cW$, which concerns only an $r$-dimensional subspace, holds if and only if $B=c\,\varphi_a^{\,r}$ for some disc automorphism $\varphi_a$. Consequently, the subspaces $B^n\cW$ are mutually orthogonal, or equivalently $M_B$ is unitarily equivalent to $M_z^r$, if and only if all zeros of $B$ coincide. The proof is based on a residue computation at the reflected zeros of $B$, which also explains the exceptional role of the Hardy space. We also show that among weighted Hardy spaces with polynomially controlled weights, the spaces $\Hl$ are characterized, up to scaling of the norm, by the kernel condition for a single Möbius factor.
\end{abstract}

\maketitle

\section{Introduction}

The shift-invariant subspaces of the Hardy space $H^2$ were described by Beurling \cite{Beu}, and Halmos \cite{Hal} placed this description in the abstract setting of shifts on Hilbert space, where the wandering subspace $\cW=\cH\ominus T\cH$ plays the central role. For operators which are close to isometries, Shimorin \cite{Shi} obtained Wold-type decompositions in which $\cH$ is generated by the wandering subspace, and the class of near-isometries considered in this paper arose in the work of Lata and Singh \cite{LS18} on sub-Hardy Hilbert spaces associated with weighted shifts, and of Lata, Singh, and the author \cite{LPS22} on spaces invariant under tuples of Blaschke factors.

It is well known that multiplication by a finite Blaschke product $B$ is an isometry on the Hardy space $H^2$, and that its Wold decomposition can be written down explicitly: the wandering subspace $\cW=H^2\ominus BH^2$ has dimension $\deg B$, the subspaces $B^n\cW$ are mutually orthogonal, and
\[
H^2=\cW\oplus B\cW\oplus B^2\cW\oplus\cdots.
\]
In other words, $M_B$ is a unilateral shift of multiplicity $\deg B$.

In this paper we look at what remains of this picture when $H^2$ is replaced by a weighted Bergman space or a Dirichlet-type space. On such spaces $M_B$ is not an isometry, and the Wold decomposition is no longer available. When $B=z$ the subspaces $z^n\cW$ are nevertheless mutually orthogonal, since the monomials are, and $M_z$ is a weighted shift. It is therefore natural to ask for which finite Blaschke products $B$ the subspaces $B^n\cW$ remain mutually orthogonal.

We show that, on the spaces considered here, this is decided by the condition $M_B^*M_B\cW\subseteq\cW$, which involves only the finite-dimensional space $\cW$, and that this condition holds only when all zeros of $B$ coincide. We first fix the spaces and the operator-theoretic conditions involved.

\subsection*{The spaces \texorpdfstring{$\Hl$}{H\_lambda}}
For $\lambda>0$ let $\Hl$ be the reproducing kernel Hilbert space on the unit disc $\D$ with kernel
\[
K^\lambda(z,w)=(1-\bar w z)^{-\lambda}=\sum_{n=0}^\infty \frac{(\lambda)_n}{n!}\,\bar w^n z^n ,
\]
where $(\lambda)_n=\lambda(\lambda+1)\cdots(\lambda+n-1)$. Equivalently, $\Hl$ consists of the analytic functions $f=\sum f_nz^n$ with
\[
\|f\|_\lambda^2=\sum_{n=0}^\infty \frac{n!}{(\lambda)_n}\,|f_n|^2<\infty.
\]
Thus $\cH_1=H^2$, $\cH_2$ is the Bergman space, $\Hl$ for $\lambda>1$ is a weighted Bergman space, and $\Hl$ for $0<\lambda<1$ is a Dirichlet-type space. Since
\[
\frac{\|z^{n+1}\|_\lambda^2}{\|z^n\|_\lambda^2}=\frac{n+1}{n+\lambda},
\]
the operator $M_z$ is a contraction that is bounded below when $\lambda>1$, an isometry when $\lambda=1$, and an expansion ($\|M_zf\|\ge\|f\|$) when $0<\lambda<1$.

\subsection*{Near-isometries and the kernel condition}
Let $T$ be a bounded operator on a Hilbert space $\cH$ and put $\cW=\ker T^*$. Following Lata and Singh \cite{LS18} and Lata, Singh, and the author \cite{LPS22}, we call $T$ a \emph{near-isometry} if there is $\delta>0$ with $\delta\|x\|\le\|Tx\|\le\|x\|$ for all $x\in\cH$, and
\begin{equation}\label{eq:NI}
T^{*k}T^{k+1}\cH\subseteq T\cH\qquad\text{for all }k\ge1 .
\end{equation}
Apart from fixing the size of $T$, the norm inequalities play no role in what follows; the structural information is contained in \eqref{eq:NI}. We show in Section~\ref{sec:prelim} that for operators with closed range, \eqref{eq:NI} is equivalent to
\begin{equation}\label{eq:KCk}
T^{*k}T^k\cW\subseteq\cW\qquad\text{for all }k\ge1,
\end{equation}
and that for left-invertible analytic operators it is equivalent to the levels $T^n\cW$ being mutually orthogonal and spanning $\cH$. The case $k=1$,
\begin{equation}\label{eq:KC}
T^*T\cW\subseteq\cW,
\end{equation}
is the \emph{kernel condition}. It was studied by Anand, Chavan, Jab\l o\'nski, and Stochel \cite{ACJS} in connection with the Cauchy dual subnormality problem for $2$-isometries. For every bounded $T$, \eqref{eq:NI} implies \eqref{eq:KCk}, and in particular \eqref{eq:KC}: if $w\in\cW$, then $\ip{T^{*k}T^kw}{Th}=\ip{w}{T^{*k}T^{k+1}h}=0$ because $T^{*k}T^{k+1}h\in T\cH\perp\cW$, so $T^{*k}T^kw\in(T\cH)^\perp=\cW$.

\subsection*{The main result}
For $a\in\D$ let $\varphi_a(z)=(a-z)/(1-\bar a z)$ be the involutive automorphism of $\D$ that interchanges $0$ and $a$.

\begin{theorem}\label{thm:main}
Let $\lambda>0$ with $\lambda\neq1$, and let $B$ be a finite Blaschke product of degree $r\ge1$. The following are equivalent.
\begin{enumerate}
\item $M_B$ on $\Hl$ satisfies the kernel condition \eqref{eq:KC}.
\item $M_B$ on $\Hl$ satisfies \eqref{eq:NI}.
\item $M_B$ on $\Hl$ is unitarily equivalent to a unilateral weighted shift on $\ell^2(\N,\C^r)$ whose weights $A_n$ are positive invertible operators with $\sup_n(\|A_n\|+\|A_n^{-1}\|)<\infty$.
\item $B=c\,\varphi_a^{\,r}$ for some $a\in\D$ and some unimodular constant $c$.
\item $M_B$ on $\Hl$ is unitarily equivalent to $M_z^r$ on $\Hl$.
\end{enumerate}
When $\lambda=1$, conditions \textup{(a)}, \textup{(b)}, \textup{(c)}, and \textup{(e)} hold for every finite Blaschke product of degree $r$.
\end{theorem}

We remark that the equivalence (b)$\Leftrightarrow$(c) holds for arbitrary left-invertible analytic operators (Proposition~\ref{prop:model}), and that (d)$\Rightarrow$(e) is a consequence of Möbius invariance. The main point of Theorem~\ref{thm:main} is therefore the implication (a)$\Rightarrow$(d). Our theorem has three features which we wish to point out:
\begin{enumerate}[label=\textup{(\roman*)}]
\item the kernel condition is assumed only for $k=1$ and only on the $r$-dimensional space $\cW$, and yet it determines the symbol $B$;
\item the result holds for every $\lambda\neq1$, including the range $0<\lambda<1$, in which $\Hl$ is not defined by an area integral;
\item the proof shows why the Hardy space is the only exception, as explained below.
\end{enumerate}

For example, if $B=z^r$, then the subspaces $B^n\cW$ are spanned by monomials and \eqref{eq:KC} holds; by Möbius invariance the same is true for $B=\varphi_a^{\,r}$. On the other hand, already for the product $B=z\varphi_a$ of degree two, with $a\neq0$, condition \eqref{eq:KC} fails on every $\Hl$ with $\lambda\neq1$ (see Proposition~\ref{prop:zphi}). Thus on $\Hl$, $\lambda\neq1$, the kernel condition is more than a device for obtaining a weighted shift model: it forces the symbol to be a power of a single automorphism.

The proof rests on the following observation. The functions in $\cW$ and in $\Hl\ominus B^2\Hl$ are linear combinations of derivatives of the kernels $(1-\bar a_jz)^{-\lambda}$, where the $a_j$ are the zeros of $B$. These kernels extend analytically across the unit circle and are singular at the reflected points $p_j=1/\bar a_j$. When $\lambda\neq1$ this singularity is either a branch point ($\lambda\notin\Z$) or a pole of order at least $2$ ($\lambda\in\{2,3,\dots\}$), and in neither case does a simple pole occur. On the other hand, the kernel condition is equivalent to the inclusion $B\cW\subseteq\Hl\ominus B^2\Hl$, and if $B$ has two distinct zeros one can find $h\in\cW$ such that $Bh$ has a simple pole at one of the points $p_j$. For $\lambda=1$ the kernel $(1-\bar a_jz)^{-1}$ itself has a simple pole at $p_j$, and the argument breaks down, as it must.

Since $M_z^r$ is a contraction which is bounded below when $\lambda>1$, and is expansive when $\lambda<1$, we obtain the following consequence of Theorem~\ref{thm:main}.

\begin{corollary}\label{cor:NI}
Let $B$ be a finite Blaschke product.
\begin{enumerate}
\item If $\lambda>1$, then $M_B$ is a near-isometry on $\Hl$ if and only if all zeros of $B$ coincide.
\item If $0<\lambda<1$, then $M_B$ satisfies \eqref{eq:NI} on $\Hl$ if and only if all zeros of $B$ coincide; in that case $M_B$ is expansive.
\end{enumerate}
\end{corollary}

\subsection*{Relation to earlier work}
For the Bergman space ($\lambda=2$), Sun, Zheng, and Zhong \cite{SZZ} proved that if $M_\varphi$, with $\varphi\in H^\infty$, is unitarily equivalent to a weighted shift of finite multiplicity with \emph{scalar} weights, then $\varphi=c\,\varphi_a^N$. Their method is based on lifting the Bergman shift to the Hardy space of the bidisc. The two results may be compared as follows.
\begin{center}
\renewcommand{\arraystretch}{1.15}
\begin{tabular}{lll}
 & Sun--Zheng--Zhong \cite{SZZ} & Theorem~\ref{thm:main}\\ \hline
spaces & Bergman space ($\lambda=2$) & all $\Hl$, $\lambda\neq1$\\
symbol & any $\varphi\in H^\infty$ & finite Blaschke product\\
hypothesis & weighted shift, scalar weights & kernel condition \eqref{eq:KC}\\
method & lifting to the bidisc & residues of kernels
\end{tabular}
\end{center}
A weighted shift with scalar weights of multiplicity $r$ satisfies \eqref{eq:KC}, since every $T^{*k}T^k$ is diagonal. For abstract operators the converse fails. Let $S$ be the weighted shift on $\ell^2(\N,\C^2)$ with
\[
A_0=\begin{pmatrix}1&0\\0&2\end{pmatrix},\qquad A_1=\begin{pmatrix}2&1\\1&2\end{pmatrix},\qquad A_n=I\quad(n\ge2).
\]
By Proposition~\ref{prop:model}, $S$ satisfies \eqref{eq:NI}, hence \eqref{eq:KC}. On $\cW=\ker S^*\cong\C^2$ we have $S^*S|_\cW=A_0^2=\operatorname{diag}(1,4)$ and $S^{*2}S^2|_\cW=A_0A_1^2A_0=\begin{psmallmatrix}5&8\\8&20\end{psmallmatrix}$, and these do not commute. For a direct sum of scalar weighted shifts all the operators $T^{*k}T^k|_{\ker T^*}$ are diagonal in one basis, so $S$ is not unitarily equivalent to such a direct sum. Thus, a priori, the hypothesis on the operator in Theorem~\ref{thm:main} is weaker than that of \cite{SZZ}. On the overlap of the two results ($\lambda=2$ and $B$ a finite Blaschke product), the implication (e)$\Rightarrow$(d) of Theorem~\ref{thm:main} is contained in \cite{SZZ} (see also Guo and Zheng \cite{GZ}, where it is obtained from the Rudin orthogonality problem), since $M_z^r$ is a direct sum of $r$ scalar weighted shifts; Theorem~\ref{thm:main} shows a posteriori that the two hypotheses are then equivalent. On the other hand, \cite{SZZ} allows arbitrary bounded symbols, whereas we treat a larger family of spaces, so neither result contains the other.

Multiplication by finite Blaschke products on the Bergman space has been studied intensively through its reducing subspaces; see Zhu \cite{Zhu00}, Stessin and Zhu \cite{SZ02}, Douglas, Sun, and Zheng \cite{DSZ}, and the monograph of Guo and Huang \cite{GH}. The method of \cite{DSZ} is based on analytic continuation of the local inverses of $B$. Our argument in Section~\ref{sec:proof} also uses analytic continuation, but of the reproducing kernels of $\Hl$ across the unit circle rather than of local inverses. On weighted Bergman spaces, Gallardo-Gutiérrez and Partington \cite{GP} describe the commutant of $M_B$ and show that, after passing to a suitable equivalent norm, $M_B$ has a reducing subspace on which it is unitarily equivalent to the shift. Gallardo-Gutiérrez, Partington, and Seco \cite{GPS} show that on a scale of weighted Dirichlet spaces including the Bergman space, every finite Blaschke product has the wandering subspace property with respect to a suitable equivalent norm. Theorem~\ref{thm:main} should be compared with these renorming results. It concerns the original norm of $\Hl$, and shows that in this norm the stronger property that the subspaces $B^n\cW$ are mutually orthogonal fails unless all zeros of $B$ coincide. The examples in Section~\ref{sec:weighted} show that this phenomenon depends on the precise norm.

\subsection*{Arbitrary weighted Hardy spaces}
The proof of Theorem~\ref{thm:main} uses the Möbius invariance of $\Hl$. Our second result shows that, among weighted Hardy spaces, the spaces $\Hl$ are in fact characterized by the kernel condition for a single Möbius factor.

\begin{theorem}\label{thm:deg1}
Let $H^2(\beta)$ be a weighted Hardy space satisfying the growth condition \textup{(P)} of Section~\ref{sec:prelim}, normalized so that $\|1\|=1$, with reproducing kernel $\sum_n\omega_n\bar w^nz^n$. Let $a\in\D\setminus\{0\}$. Then $M_{\varphi_a}$ satisfies the kernel condition \eqref{eq:KC} if and only if
\[
\omega_n=\frac{(q)_n}{n!}\quad\text{for all }n\ge0,\qquad\text{where }q=\omega_1 ,
\]
that is, if and only if $H^2(\beta)=\cH_q$ isometrically. In particular, the condition does not depend on $a$.
\end{theorem}

The ``if'' part is a consequence of the Möbius invariance of $\cH_q$ (Lemma~\ref{lem:mobius}). The converse is the substance of Theorem~\ref{thm:deg1}: the kernel condition for one Möbius factor, which is much weaker than invariance under the whole automorphism group, already forces the kernel to be $(1-\bar wz)^{-q}$.

Thus Theorem~\ref{thm:main} restricts the symbol when the space is one of the $\Hl$, while Theorem~\ref{thm:deg1} restricts the space when the symbol is a Möbius factor; in the latter case the whole kernel sequence is determined by $\omega_1$. For instance, on the spaces $D_\alpha$ with norm $\sum(n+1)^\alpha|f_n|^2$, the operator $M_{\varphi_a}$ ($a\neq0$) fails \eqref{eq:KC} unless $\alpha\in\{0,-1\}$ (Corollary~\ref{cor:Dalpha}). Theorem~\ref{thm:deg1} does not extend verbatim to higher degree; Proposition~\ref{prop:sharp} gives weighted Hardy spaces other than the $\Hl$ on which every $M_{z^mB_1}$ satisfies \eqref{eq:NI}. Finally, for $B=z\varphi_a$ we determine exactly which weighted Hardy spaces support the kernel condition (Proposition~\ref{prop:zphi}).

\subsection*{Organization}
The paper is organized as follows. In Section~\ref{sec:prelim} we collect the necessary facts from operator theory and function theory: the equivalence of \eqref{eq:NI} and \eqref{eq:KCk}, the weighted shift model, an explicit description of $\cW$, and the Möbius unitaries on $\Hl$. Section~\ref{sec:proof} contains the proof of Theorem~\ref{thm:main}. In Section~\ref{sec:weighted} we prove Theorem~\ref{thm:deg1}, give the example showing that it does not extend to higher degree, and state some open questions.

\section{Definitions and preliminaries}\label{sec:prelim}

\subsection{Operator theory}
Throughout, $T$ is a bounded operator on a Hilbert space $\cH$ and $\cW=\ker T^*$. We call $T$ \emph{analytic} if $\bigcap_{n\ge0}T^n\cH=\{0\}$.

\begin{lemma}\label{lem:KC}
Suppose $T$ has closed range. Then \eqref{eq:NI} holds if and only if \eqref{eq:KCk} holds.
\end{lemma}

\begin{proof}
We first note that $T\cH=\cW^\perp$, since the range of $T$ is closed. Let $h\in\cH$, $w\in\cW$, and $k\ge1$. Then
\begin{equation}\label{eq:basic}
\ip{T^{*k}T^{k+1}h}{w}=\ip{T^{k+1}h}{T^kw}=\ip{Th}{T^{*k}T^kw}.
\end{equation}
Now \eqref{eq:NI} holds if and only if the left side of \eqref{eq:basic} vanishes for all $h$ and $w$. By \eqref{eq:basic}, this happens if and only if $T^{*k}T^kw\perp T\cH$ for every $w\in\cW$, that is, $T^{*k}T^kw\in(T\cH)^\perp=\cW$. This completes the proof.
\end{proof}

The next proposition describes the operators under consideration. We stress that it is stated for \emph{left-invertible analytic} operators, and not for arbitrary operators satisfying \eqref{eq:NI}; every $M_B$ considered below has both properties by Lemma~\ref{lem:division}(c). The result is essentially known and is closely related to the Wold-type decompositions of Shimorin \cite{Shi}; we include a short proof for the reader's convenience. The invertibly weighted shifts in (c) were studied by Lambert \cite{Lam}, who also showed that every invertibly weighted shift is unitarily equivalent to one with positive weights.

\begin{proposition}\label{prop:model}
Let $T$ be left-invertible and analytic. The following are equivalent.
\begin{enumerate}
\item $T$ satisfies \eqref{eq:NI}.
\item The subspaces $T^n\cW$, $n\ge0$, are mutually orthogonal, and \[\cH=\textstyle\bigoplus_{n\ge0}T^n\cW.\]
\item There are positive invertible operators $A_n$ on $\cW$ with $\sup_n\|A_n\|<\infty$ and $\sup_n\|A_n^{-1}\|<\infty$ such that $T$ is unitarily equivalent to the weighted shift
\[
S(x_0,x_1,x_2,\dots)=(0,A_0x_0,A_1x_1,\dots)\quad\text{on }\ell^2(\N,\cW).
\]
\end{enumerate}
\end{proposition}

\begin{proof}
We first note that, since $T$ is bounded below, so is every power $T^n$; hence $T^n\cW$ and $T^n\cH$ are closed for every $n$.

(a)$\Rightarrow$(b). Let $j\ge1$, $w\in\cW$, $h\in\cH$. By Lemma~\ref{lem:KC}, $T^{*j}T^jw\in\cW\perp T\cH$, so $\ip{T^jw}{T^{j+1}h}=\ip{T^{*j}T^jw}{Th}=0$. The case $j=0$ is the definition of $\cW$. Therefore $T^j\cW\perp T^{j+1}\cH$ for all $j\ge0$. Applying $T^n$ to $\cH=\cW+T\cH$ gives $T^n\cH=T^n\cW+T^{n+1}\cH$, an orthogonal sum of closed subspaces. By induction,
\[
\cH=\cW\oplus T\cW\oplus\cdots\oplus T^{n-1}\cW\oplus T^n\cH\qquad(n\ge1).
\]
In particular the levels are mutually orthogonal. Let $P_j$ be the orthogonal projection onto $T^j\cW$ and, for $x\in\cH$, let $y=x-\sum_{j\ge0}P_jx$. For each $n$,
\[
y=\Bigl(x-\sum_{j<n}P_jx\Bigr)-\sum_{j\ge n}P_jx\in T^n\cH,
\]
since the first term lies in $T^n\cH$ by the displayed decomposition and $T^n\cH$ is a closed subspace containing $T^j\cW$ for $j\ge n$. Hence $y\in\bigcap_nT^n\cH=\{0\}$, which proves (b). This is the only point at which analyticity is used.

(b)$\Rightarrow$(a). Since $T$ is bounded below, \[T\cH=T\Bigl(\bigoplus_{n\ge0}T^n\cW\Bigr)=\bigoplus_{n\ge1}T^n\cW.\] For $w,v\in\cW$, $k\ge1$, $n\ge1$, we have $\ip{T^{*k}T^kw}{T^nv}=\ip{T^kw}{T^{k+n}v}=0$, because $k\neq k+n$. Hence $T^{*k}T^kw\perp T\cH$, so $T^{*k}T^kw\in\cW$, and Lemma~\ref{lem:KC} gives (a).

(b)$\Rightarrow$(c). The restriction $T_n=T|_{T^n\cW}$ maps $T^n\cW$ bijectively onto $T^{n+1}\cW$ and is bounded below. Put $U_0=I_\cW$. Suppose a unitary $U_n\colon\cW\to T^n\cW$ has been chosen. The operator $S_n=T_nU_n\colon\cW\to T^{n+1}\cW$ is invertible. Its polar decomposition $S_n=V_n|S_n|$ has $V_n\colon\cW\to T^{n+1}\cW$ unitary. Set $U_{n+1}=V_n$ and $A_n=|S_n|$. Then $TU_n=U_{n+1}A_n$, with $\|A_n\|\le\|T\|$ and $\|A_n^{-1}\|\le c^{-1}$, where $\|Tx\|\ge c\|x\|$. By (b), $U(x_n)_n=\sum_nU_nx_n$ is a unitary from $\ell^2(\N,\cW)$ onto $\cH$, and $TU=US$.

(c)$\Rightarrow$(b). For $S$ we have $\ker S^*=\cW\oplus0\oplus0\oplus\cdots$, and $S^n\ker S^*$ is the $n$th coordinate copy of $\cW$, because each $A_j$ is invertible. These are mutually orthogonal and span $\ell^2(\N,\cW)$. Since property (b) is preserved by unitary equivalence, this completes the proof.
\end{proof}

\begin{remark*}
The class in Proposition~\ref{prop:model} is closed under Cauchy duality. If $T$ is left-invertible, its Cauchy dual is $T'=T(T^*T)^{-1}$ \cite{Shi}. For the model $S$ we have $S^*S=\operatorname{diag}(A_n^2)$, so $S'$ is the weighted shift with weights $A_n^{-1}$. Cauchy duality therefore exchanges contractive and expansive members of the class, in the same way that it exchanges the Bergman shift and the Dirichlet shift.
\end{remark*}

\subsection{Weighted Hardy spaces}
Let $\beta=(\beta_n)_{n\ge0}$ be positive, and let $H^2(\beta)$ be the space of analytic $f=\sum f_nz^n$ with $\|f\|^2=\sum\beta_n^2|f_n|^2<\infty$ \cite{Shields}. Put $\omega_n=\beta_n^{-2}$. We assume the polynomial growth condition
\[
\textup{(P)}\qquad \frac{\beta_{n+j}}{\beta_n}\le C(1+j)^c\quad\text{and}\quad\frac{\beta_n}{\beta_{n+j}}\le C(1+j)^c\qquad(n,j\ge0)
\]
for some constants $C,c>0$. Under (P), point evaluations on $\D$ are bounded, and $H^2(\beta)$ is a reproducing kernel Hilbert space with kernel $K_w(z)=\sum\omega_n\bar w^nz^n$. For $t\ge0$ write $K_w^{(t)}=\partial_{\bar w}^tK_w$. Termwise differentiation shows that $f^{(t)}(w)=\ip{f}{K^{(t)}_w}$ for all $f\in H^2(\beta)$.

The spaces $\Hl$ satisfy (P). Indeed $\beta_{n+j}^2/\beta_n^2=\prod_{i=n}^{n+j-1}\frac{i+1}{i+\lambda}$. If $\lambda\ge1$, this lies between $\prod_{i=0}^{j-1}\frac{i+1}{i+\lambda}=j!/(\lambda)_j$ and $1$, because $(x+1)/(x+\lambda)$ increases in $x$. If $\lambda<1$, then $(x+1)/(x+\lambda)$ decreases in $x$, so the product lies between $1$ and $j!/(\lambda)_j$. Moreover $j!/(\lambda)_j\asymp(1+j)^{1-\lambda}$. The spaces $D_\alpha$, where $\beta_n^2=(n+1)^\alpha$, satisfy (P) trivially.

\begin{lemma}\label{lem:division}
Assume \textup{(P)}. Let $B$ be a finite Blaschke product with distinct zeros $a_1,\dots,a_s$ of multiplicities $m_1,\dots,m_s$, and let $r=\sum m_j$.
\begin{enumerate}
\item Every function holomorphic on a neighbourhood of $\overline\D$ is a multiplier of $H^2(\beta)$. In particular $M_B$ is bounded.
\item $BH^2(\beta)=\{f\in H^2(\beta):f^{(t)}(a_j)=0\text{ for }0\le t<m_j,\ 1\le j\le s\}$.
\item $M_B$ is bounded below and analytic.
\item $\cW=H^2(\beta)\ominus BH^2(\beta)=\spn\{K_{a_j}^{(t)}:0\le t<m_j,\ 1\le j\le s\}$, and these $r$ vectors are linearly independent.
\item $\cV_2:=H^2(\beta)\ominus B^2H^2(\beta)=\spn\{K_{a_j}^{(t)}:0\le t<2m_j,\ 1\le j\le s\}$.
\item $M_B$ satisfies \eqref{eq:KC} if and only if $B\cW\subseteq\cV_2$.
\end{enumerate}
\end{lemma}

\begin{proof}
(a) By (P), $\|M_z^j\|=\sup_n\beta_{n+j}/\beta_n\le C(1+j)^c$. If $g=\sum g_jz^j$ is holomorphic on a disc of radius $R>1$, then $\sum_j|g_j|\,\|M_z^j\|<\infty$. So $\sum g_jM_z^j$ converges in operator norm. Its action on polynomials is multiplication by $g$, and since point evaluations are bounded, it is multiplication by $g$ on all of $H^2(\beta)$.

(b) The inclusion $\subseteq$ is clear. For the reverse, let $L$ be the backward shift $Lf=\sum_{n\ge0}f_{n+1}z^n$. Then $\|L^j\|=\sup_n\beta_n/\beta_{n+j}\le C(1+j)^c$, so for $a\in\D$ the series $Q_a=\sum_{k\ge0}a^kL^{k+1}$ converges in norm. Since $(z^m-a^m)/(z-a)=\sum_{k=0}^{m-1}a^kz^{m-1-k}$, we have $Q_af=(f-f(a))/(z-a)$ for polynomials $f$, hence for all $f$ by continuity. Consequently, if $f(a)=0$ then $f=(z-a)g$ with $g=Q_af\in H^2(\beta)$. Moreover $g$ vanishes to order one less than $f$ at $a$, and to the same order as $f$ at every other point of $\D$. Iterating, every $f$ in the right side of (b) has the form $\prod_j(z-a_j)^{m_j}g$ with $g\in H^2(\beta)$. Since $\prod_j(1-\bar a_jz)^{m_j}$ is a polynomial, hence a multiplier, $f=B\cdot\bigl(c\prod_j(1-\bar a_jz)^{m_j}g\bigr)\in BH^2(\beta)$ for a suitable unimodular $c$.

(c) By (b), $\ran M_B$ is the intersection of the kernels of finitely many bounded functionals, hence closed. Since $M_B$ is injective, it is bounded below by the open mapping theorem. Every function in $\bigcap_nB^nH^2(\beta)$ vanishes to infinite order at $a_1$, so it is $0$.

(d) and (e) follow from (b), applied to $B$ and to $B^2$, together with $f^{(t)}(a)=\ip{f}{K^{(t)}_a}$. The functionals $f\mapsto f^{(t)}(a_j)$ are linearly independent on polynomials (Hermite interpolation), so the representing vectors are linearly independent.

(f) For $w\in\cW$ and $h\in H^2(\beta)$, $\ip{M_B^*M_Bw}{Bh}=\ip{Bw}{B^2h}$. Since $BH^2(\beta)=\cW^\perp$, the vector $M_B^*M_Bw$ lies in $\cW$ exactly when $Bw\perp B^2H^2(\beta)$, that is, when $Bw\in\cV_2$. This completes the proof.
\end{proof}

By Lemma~\ref{lem:division}(c), Proposition~\ref{prop:model} applies to $M_B$ on every $H^2(\beta)$ satisfying (P), and $\dim\cW=\deg B$.

Lemma~\ref{lem:division} reduces the kernel condition to a question about explicit functions. Indeed, $\cW$ is spanned by derivatives of kernels at the zeros of $B$ up to the multiplicities of these zeros, $\cV_2$ is spanned by derivatives up to twice the multiplicities, and \eqref{eq:KC} holds precisely when $B\cW\subseteq\cV_2$. The rest of the paper is devoted to the study of this inclusion.

\subsection{The spaces \texorpdfstring{$\Hl$}{H\_lambda}}
On $\Hl$ the derivative kernels are explicit. Differentiating $(1-\bar az)^{-\lambda}$ in $\bar a$ gives
\begin{equation}\label{eq:dker}
K^{(t)}_a(z)=(\lambda)_t\,z^t(1-\bar az)^{-\lambda-t}.
\end{equation}
Here and below, for $a\in\D$ we write $u_a(z)=1-\bar az$. Powers $u_a^{-\mu}$ on $\D$ are defined with the principal branch, which is legitimate because $\operatorname{Re}u_a>0$ on $\D$. We write $\cP_m$ for the polynomials of degree at most $m$.

\begin{lemma}\label{lem:span}
Let $a\in\D$, $\lambda>0$, and $m\ge1$. Then
\[
\spn\{K^{(t)}_a:0\le t<m\}=u_a^{-\lambda-m+1}\cdot\cP_{m-1}.
\]
\end{lemma}

\begin{proof}
By \eqref{eq:dker}, $K^{(t)}_a=(\lambda)_t\,u_a^{-\lambda-m+1}\cdot z^tu_a^{m-1-t}$. The $m$ polynomials $z^tu_a^{m-1-t}$, $0\le t<m$, lie in $\cP_{m-1}$, and since $u_a(0)=1$ the $t$th one vanishes at $0$ to order exactly $t$. Hence they are linearly independent and form a basis of $\cP_{m-1}$.
\end{proof}

We also need the invariance of $\Hl$ under the automorphisms of $\D$. This is classical (see \cite{AFP} for the theory of Möbius invariant spaces), but we include the short proof, since we use it for all $\lambda>0$, including the range $0<\lambda<1$ in which $\Hl$ is not defined by an area integral.

\begin{lemma}\label{lem:mobius}
Let $\lambda>0$ and $a\in\D$. The operator
\[
U_af=(1-|a|^2)^{\lambda/2}\,u_a^{-\lambda}\cdot(f\circ\varphi_a)
\]
is unitary on $\Hl$, and $U_aM_gU_a^{-1}=M_{g\circ\varphi_a}$ for every multiplier $g$ of $\Hl$.
\end{lemma}

\begin{proof}
A direct computation gives
\[
1-\varphi_a(z)\overline{\varphi_a(w)}=\frac{(1-|a|^2)(1-z\bar w)}{(1-\bar az)(1-a\bar w)}\qquad(z,w\in\D).
\]
Raise both sides to the power $-\lambda$. Each side is of the form $\exp(-\lambda\,\ell)$ for a continuous logarithm $\ell$ of the same nonvanishing function on the simply connected set $\D\times\D$. The two logarithms differ by a continuous function with values in $2\pi i\Z$, hence by a constant, and they agree at $(0,0)$, where both sides equal $(1-|a|^2)^{-\lambda}$. Therefore, with $J(z)=(1-|a|^2)^{\lambda/2}u_a(z)^{-\lambda}$,
\[
J(z)\,\overline{J(w)}\,K^\lambda(\varphi_a(z),\varphi_a(w))=K^\lambda(z,w).
\]
By the pull-back theorem for reproducing kernels \cite{PR}, $f\mapsto J\cdot(f\circ\varphi_a)$ maps $\Hl$ onto the space with kernel $J(z)\overline{J(w)}K^\lambda(\varphi_a(z),\varphi_a(w))=K^\lambda(z,w)$, that is, onto $\Hl$ itself, and it is a coisometry. It is injective because $\varphi_a$ is onto and $J$ has no zeros, so it is unitary. Finally, the intertwining relation follows from the identity $U_a(gf)=(g\circ\varphi_a)\,U_af$. This completes the proof.
\end{proof}

\begin{corollary}\label{cor:normalize}
If $B$ is a finite Blaschke product and $a\in\D$, then $M_B$ and $M_{B\circ\varphi_a}$ are unitarily equivalent on $\Hl$. The zeros of $B\circ\varphi_a$ are the points $\varphi_a(a_j)$, with the same multiplicities. In particular, if $B=c\,\varphi_a^{\,r}$, then $M_B$ is unitarily equivalent to $M_{cz^r}$, hence to $M_z^r$.
\end{corollary}

\begin{proof}
The first two assertions follow from Lemma~\ref{lem:mobius}, since $\varphi_a$ is a conformal involution of $\D$. For the last, $c\,\varphi_a^{\,r}\circ\varphi_a=cz^r$, and $M_{cz^r}=cM_z^r$ is unitarily equivalent to $M_z^r$ via the unitary $f(z)\mapsto f(\zeta z)$, where $\zeta^r=c$.
\end{proof}

\section{Proof of the main result}\label{sec:proof}

Throughout this section $\lambda>0$, $\lambda\neq1$, and $B$ is a finite Blaschke product with distinct zeros $a_1,\dots,a_s$, where $s\ge2$, of multiplicities $m_1,\dots,m_s$. We fix an index $j$ for which $m_j$ is minimal, and we assume that $a_j\neq0$; in the proof of Theorem~\ref{thm:main} we shall see that this can always be arranged. We also fix an index $i\neq j$, so that $m_i\ge m_j$, and we write
\[
a=a_j,\qquad b=a_i,\qquad m=m_j,\qquad p=1/\bar a .
\]
Note that $|p|>1$. Let $\cR=\{1/\bar a_l:a_l\neq0\}$ be the set of reflected zeros of $B$; this is a finite set outside $\overline\D$. We choose $\delta>0$ so small that the closed disc $\overline{D(p,\delta)}$ meets neither $\overline\D$ nor $\cR\setminus\{p\}$, a point $z_0$ with $0<|z_0-p|<\delta$, and a path $\gamma$ from $0$ to $z_0$ in $\C\setminus\cR$.

By Lemma~\ref{lem:division}(e) and Lemma~\ref{lem:span}, every $F\in\cV_2$ can be written as
\begin{equation}\label{eq:Fform}
F=\sum_{l=1}^s u_{a_l}^{-\lambda-2m_l+1}Q_l,\qquad Q_l\in\cP_{2m_l-1},
\end{equation}
and every element of $\cW$ has the same form with $2m_l$ replaced by $m_l$. Each term $u_{a_l}^{-\mu}Q_l$ continues analytically along every path in $\C\setminus\cR$, starting from its principal-branch definition on $\D$; when $a_l=0$ the term is a polynomial.

We now prove two lemmas. The hypothesis $\lambda\neq1$ is used only in the first of them.

\begin{lemma}\label{lem:residue}
Let $F\in\cV_2$. Suppose that the continuation of $F$ along $\gamma$ extends to a single-valued holomorphic function $G$ on the punctured disc $D(p,\delta)\setminus\{p\}$. Then $\Res_{z=p}G=0$.
\end{lemma}

\begin{proof}
We write $F$ as in \eqref{eq:Fform} and continue each term along $\gamma$. We first note that for $l\neq j$ the term $u_{a_l}^{-\lambda-2m_l+1}Q_l$ continues to a holomorphic function on the whole disc $D(p,\delta)$. Indeed, $u_{a_l}$ has no zero on this simply connected disc, so the continued branch is $\exp\bigl(-(\lambda+2m_l-1)\,L_l\bigr)Q_l$ for some holomorphic logarithm $L_l$ of $u_{a_l}$ on the disc. Let $E$ denote the sum of these terms. Then $G_j:=G-E$ is single-valued and holomorphic on the punctured disc, and near $z_0$ it agrees with a branch of $u_a^{-\mu}Q_j$, where $\mu=\lambda+2m-1$. The rest of the proof is divided into the following two cases.

\textbf{Case I.} $\lambda\notin\Z$. We continue $G_j$ once around the circle $|z-p|=|z_0-p|$. The branch of $u_a^{-\mu}$ is then multiplied by $e^{\pm2\pi i\mu}=e^{\pm2\pi i\lambda}\neq1$, whereas $G_j$, being single-valued, returns to itself. Therefore $(e^{\pm2\pi i\lambda}-1)G_j=0$, and so $G_j\equiv0$. Hence $G=E$ is holomorphic on $D(p,\delta)$, and its residue at $p$ is $0$.

\textbf{Case II.} $\lambda=N\in\Z$ with $N\ge2$. In this case everything is rational and $G_j=u_a^{-N-2m+1}Q_j$. We expand the polynomial $Q_j$ in powers of $u_a$, say $Q_j=\sum_{k=0}^{2m-1}q_ku_a^k$. Then $G_j=\sum_k q_ku_a^{\,k-N-2m+1}$, and every exponent $k-N-2m+1$ is at most $-N\le-2$. Since $u_a=-\bar a(z-p)$, it follows that $G_j$ is a linear combination of the functions $(z-p)^{-e}$ with $e\ge2$, so that its residue at $p$ is $0$. As $E$ is holomorphic at $p$, we again obtain $\Res_pG=0$.

This completes the proof.
\end{proof}

We note that for $\lambda=1$ the exponent $-N$ in Case~II equals $-1$, and the lemma fails. This is precisely the point at which the argument breaks down for the Hardy space.

The next lemma provides a vector $h\in\cW$ for which $Bh$ has a nonzero residue at $p$. It is here that we use the fact that $a$ is a zero of minimal multiplicity.

\begin{lemma}\label{lem:test}
There is $h\in\cW$ with the following property: the continuation of $h$ along $\gamma$ extends holomorphically to $D(p,\delta)$, and the resulting meromorphic function $Bh$ on $D(p,\delta)$ satisfies $\Res_{z=p}(Bh)\neq0$.
\end{lemma}

\begin{proof}
We first note that near $p$ we can write $B=u_a^{-m}g$, where
\[
g=c\,(z-a)^m\prod_{l\neq j}\Bigl(\frac{z-a_l}{u_{a_l}}\Bigr)^{m_l}
\]
is holomorphic on $D(p,\delta)$. Moreover $g(p)\neq0$, because $p\notin\D$ and $u_{a_l}(p)=1-\bar a_l/\bar a\neq0$ for $l\neq j$.

Let $\cW_b=\spn\{K^{(t)}_b:t<m_i\}\subseteq\cW$. By Lemma~\ref{lem:span}, $\cW_b=u_b^{-\lambda-m_i+1}\cdot\cP_{m_i-1}$. Since $b\neq a$, the argument used in the proof of Lemma~\ref{lem:residue} shows that the continuation of $u_b^{-\lambda-m_i+1}$ along $\gamma$ extends to a holomorphic, nonvanishing function $v$ on $D(p,\delta)$. Hence every $h\in\cW_b$ continues to $v\cdot R$ for some $R\in\cP_{m_i-1}$.

Now let $h=vR$. Then $Bh=u_a^{-m}\,gvR$, and the coefficient of $u_a^{-1}$ in the Laurent expansion of $Bh$ at $p$ equals the coefficient of $u_a^{m-1}$ in the Taylor expansion of $gvR$ in powers of $u_a$. Since $gv$ is holomorphic and nonvanishing at $p$, multiplication by $gv$ is a bijection on $(m-1)$-jets at $p$. Moreover, since $m\le m_i$, every $(m-1)$-jet at $p$ is realized by some $R\in\cP_{m_i-1}$. We choose $R$ so that the $(m-1)$-jet of $gvR$ at $p$ is $u_a^{m-1}$. Then the coefficient of $u_a^{-1}$ in $Bh$ is $1$, and since $u_a=-\bar a(z-p)$, we get $\Res_p(Bh)=-1/\bar a\neq0$. This completes the proof.
\end{proof}

We are now in a position to prove Theorem~\ref{thm:main}.

\begin{proof}[Proof of Theorem~\ref{thm:main}]
We first dispose of the elementary implications. The implication (b)$\Rightarrow$(a) is trivial, the equivalence (b)$\Leftrightarrow$(c) is Proposition~\ref{prop:model}, which applies by Lemma~\ref{lem:division}(c) with $\dim\cW=r$, and (d)$\Rightarrow$(e) is Corollary~\ref{cor:normalize}. To see that (e)$\Rightarrow$(b), note that unitary equivalence preserves \eqref{eq:NI}, so it suffices to consider $T=M_z^r$ on $\Hl$. Its kernel $\ker T^*$ is spanned by $1,z,\dots,z^{r-1}$, and every $T^{*k}T^k$ is diagonal in the orthogonal basis $(z^n)$, so it maps $\ker T^*$ into itself. Thus \eqref{eq:KCk} holds, and Lemma~\ref{lem:KC} gives \eqref{eq:NI}.

When $\lambda=1$, the operator $M_B$ is a pure isometry with $\dim\ker M_B^*=r$, and so is $M_z^r$. Hence $M_B^{*k}M_B^k=I$, so that \eqref{eq:KCk} holds trivially; this gives (a), (b) and (c), and (e) follows from the Wold decomposition.

It remains to show that (a)$\Rightarrow$(d) when $\lambda\neq1$. Suppose that $M_B$ satisfies \eqref{eq:KC} on $\Hl$, and suppose, to the contrary, that $B$ has $s\ge2$ distinct zeros $a_1,\dots,a_s$, with multiplicities $m_1,\dots,m_s$. Choose $j$ with $m_j$ minimal. If $a_j=0$, we replace $B$ by $B\circ\varphi_c$ for some $c\in\D\setminus\{0\}$. By Corollary~\ref{cor:normalize} this affects neither \eqref{eq:KC} nor the multiplicities, and it moves the zero $0$ to $\varphi_c(0)=c\neq0$. Thus we may assume that $a_j\neq0$, so that the standing assumptions of this section are satisfied.

Let $h$ be as in Lemma~\ref{lem:test}. By \eqref{eq:KC} and Lemma~\ref{lem:division}(f), we have $F:=Bh\in\cV_2$. The identity $F=Bh$ holds on $\D$, and since $B$ is rational with no poles on $\gamma$, it persists under continuation along $\gamma$. Therefore the continuation of $F$ along $\gamma$ is the germ at $z_0$ of the meromorphic function $Bh$ of Lemma~\ref{lem:test}, which is single-valued and holomorphic on $D(p,\delta)\setminus\{p\}$. Now Lemma~\ref{lem:residue} gives $\Res_p(Bh)=0$, while Lemma~\ref{lem:test} gives $\Res_p(Bh)\neq0$. This contradiction shows that $B$ has only one distinct zero $a$, of multiplicity $r$. Hence $B$ is a unimodular multiple of $\bigl((z-a)/(1-\bar az)\bigr)^r=(-1)^r\varphi_a^{\,r}$, which is (d). This completes the proof.
\end{proof}

\begin{remark*}
The normalization in the above proof is essential. If the zero of minimal multiplicity were at the origin, the corresponding reflected point would be $\infty$, and the residue argument could not be applied. On $\Hl$ this situation is avoided by means of the Möbius unitaries of Lemma~\ref{lem:mobius}. No such unitaries are available on a general weighted Hardy space, which is the setting of the next section.
\end{remark*}

\begin{proof}[Proof of Corollary~\ref{cor:NI}]
(a) Let $\lambda>1$. Since $M_z$ is a contraction on $\Hl$, von Neumann's inequality gives $\|M_B\|\le\sup_\D|B|=1$, and by Lemma~\ref{lem:division}(c), $M_B$ is bounded below. Hence $M_B$ is a near-isometry if and only if \eqref{eq:NI} holds, and the assertion follows from Theorem~\ref{thm:main}.

(b) If all zeros of $B$ coincide, then $M_B$ is unitarily equivalent to $M_z^r$, which is expansive since $M_z$ is. The converse follows from Theorem~\ref{thm:main}.
\end{proof}

\section{Weighted Hardy spaces}\label{sec:weighted}

\subsection{Degree one}
The proof of Theorem~\ref{thm:deg1} is a direct computation with Taylor coefficients.

\begin{proof}[Proof of Theorem~\ref{thm:deg1}]
We first note that $M_{\varphi_a}=-M_{\psi}$, where $\psi(z)=(z-a)/(1-\bar az)$, so it suffices to consider $\psi$. By Lemma~\ref{lem:division}, $\cW=\C K_a$ and $\cV_2=\spn\{K_a,K^{(1)}_a\}$. So \eqref{eq:KC} holds if and only if there are constants $c_0,c_1$ with $\psi K_a=c_0K_a+c_1K^{(1)}_a$. Multiplying by the invertible multiplier $1-\bar az$, this becomes
\[
(z-a)K_a=(1-\bar az)\bigl(c_0K_a+c_1K^{(1)}_a\bigr).
\]
Write $b=\bar a$ and $s=|a|^2\in(0,1)$, and recall that $K_a=\sum\omega_nb^nz^n$ and $K^{(1)}_a=\sum n\omega_nb^{n-1}z^n$. Set $\omega_{-1}=0$. Comparing coefficients of $z^n$ gives
\[
\omega_{n-1}b^{n-1}-a\,\omega_nb^n=c_0b^n(\omega_n-\omega_{n-1})+c_1b^{n-1}\bigl(n\omega_n-(n-1)\omega_{n-1}\bigr).
\]
For $n=0$ this reads $c_0=-a$, since $\omega_0=1$. For $n\ge1$ divide by $b^{n-1}\neq0$ and substitute $c_0=-a$. The terms $\pm s\,\omega_n$ cancel and we get
\begin{equation}\label{eq:recur}
(1-s)\,\omega_{n-1}=c_1\bigl(n\omega_n-(n-1)\omega_{n-1}\bigr)\qquad(n\ge1).
\end{equation}
At $n=1$ this gives $c_1=(1-s)/\omega_1$. Substituting back and dividing by $1-s\neq0$,
\[
n\,\omega_n=(n-1+\omega_1)\,\omega_{n-1}\qquad(n\ge1),
\]
which is equivalent to $\omega_n=(\omega_1)_n/n!$. Conversely, if $\omega_n=(q)_n/n!$ with $q=\omega_1$, then $c_0=-a$ and $c_1=(1-s)/q$ satisfy every coefficient equation, so \eqref{eq:KC} holds. Since the resulting condition on $\omega$ does not involve $a$, this completes the proof.
\end{proof}

\begin{corollary}\label{cor:Dalpha}
Let $D_\alpha$ be the weighted Hardy space with $\beta_n^2=(n+1)^\alpha$. If $\alpha\notin\{0,-1\}$ and $a\in\D\setminus\{0\}$, then $M_{\varphi_a}$ does not satisfy \eqref{eq:KC} on $D_\alpha$.
\end{corollary}

\begin{proof}
Here $\omega_n=(n+1)^{-\alpha}$. The recursion of Theorem~\ref{thm:deg1} at $n=2$ requires $2\omega_2=(1+\omega_1)\omega_1$, that is, $2\cdot3^{-\alpha}=2^{-\alpha}+4^{-\alpha}$. This says that $g(x)=x^{-\alpha}$ takes at $3$ the average of its values at $2$ and $4$. But $g''(x)=\alpha(\alpha+1)x^{-\alpha-2}$ has constant nonzero sign when $\alpha\notin\{0,-1\}$, so $g$ is strictly convex or strictly concave, and the equality fails.
\end{proof}

The two exceptional values correspond to the Hardy and Bergman spaces:
\begin{center}
\renewcommand{\arraystretch}{1.15}
\begin{tabular}{lll}
space & kernel coefficients $\omega_n$ & \eqref{eq:KC} for $M_{\varphi_a}$, $a\neq0$\\ \hline
$D_0=H^2=\cH_1$ & $1$ & holds\\
$D_{-1}=\cH_2$ (Bergman) & $n+1$ & holds\\
$D_\alpha$, $\alpha\notin\{0,-1\}$ & $(n+1)^{-\alpha}$ & fails
\end{tabular}
\end{center}
This shows that the kernel condition depends on the \emph{exact} weight sequence, and not only on its growth. For instance, $D_\alpha$ and $\cH_{1-\alpha}$ have comparable norms when $\alpha<1$, since $(1-\alpha)_n/n!\asymp(n+1)^{-\alpha}$. Yet $M_{\varphi_a}$ satisfies \eqref{eq:KC} on the second space and not on the first unless $\alpha\in\{0,-1\}$. This is in line with what is known for the Dirichlet space $D_1$: there, with the norms considered by Zhao \cite{Zhao} and by Chen and Xu \cite{CX}, the operator $M_B$ is unitarily equivalent to $M_{z^n}$, $n>1$, only when $B$ is a unimodular multiple of $z^n$, so that Möbius factors play no special role.

\subsection{Higher degree}
Theorem~\ref{thm:deg1} does not extend verbatim to Blaschke products of higher degree, since a zero of $B$ at the origin allows finitely many weights to be changed arbitrarily.

\begin{proposition}\label{prop:sharp}
Let $m\ge1$, let $\beta_0,\dots,\beta_{m-1}>0$ be arbitrary, and let $\beta_n=1$ for $n\ge m$. Let $B=z^mB_1$, where $B_1$ is any finite Blaschke product. Then $M_B$ on $H^2(\beta)$ satisfies \eqref{eq:NI}. In fact $M_B^{*k}M_B^k=G$ for every $k\ge1$, where $G$ is the diagonal operator $Gz^n=\beta_n^{-2}z^n$.
\end{proposition}

\begin{proof}
Write $T=M_B$ and let $\ip{\cdot}{\cdot}_2$ be the inner product of $H^2$. Every function in $z^mH^2(\beta)$ has vanishing coefficients below $m$. On such functions the norm of $H^2(\beta)$ coincides with the $H^2$ norm. Since $B^kf\in z^mH^2(\beta)$ and $B^k$ is inner,
\[
\|T^kf\|^2=\|B^kf\|_2^2=\|f\|_2^2=\ip{Gf}{f}\qquad(f\in H^2(\beta)),
\]
so $T^{*k}T^k=G$. Now let $w\in\cW$ and $h\in H^2(\beta)$. Then $\ip{Gw}{Bh}=\ip{w}{Bh}_2$, and, since the coefficients of $Bh$ vanish below $m$, also $\ip{w}{Bh}_2=\ip{w}{Bh}=0$. Thus $Gw\in(BH^2(\beta))^\perp=\cW$, so \eqref{eq:KCk} holds. Finally, the norm of $H^2(\beta)$ is equivalent to that of $H^2$, so $T$ has closed range, and Lemma~\ref{lem:KC} gives \eqref{eq:NI}. This completes the proof.
\end{proof}

Unless all $\beta_n$ equal $1$, the space in Proposition~\ref{prop:sharp} is not one of the $\Hl$, and $M_{\varphi_a}$ ($a\neq0$) fails \eqref{eq:KC} on it. Indeed, the kernel condition is unchanged if the norm is multiplied by a constant, so we may apply Theorem~\ref{thm:deg1} to the normalized coefficients $\omega_n/\omega_0$. It would give $\omega_n/\omega_0=(q)_n/n!$. Since $\omega_n=1$ for $n\ge m$, the ratio $(q)_{n+1}/(q)_n\cdot n!/(n+1)!=(n+q)/(n+1)$ must equal $1$ for large $n$, so $q=1$ and $\omega_n=\omega_0$ for all $n$, that is, all $\beta_n$ equal $1$. The operators in Proposition~\ref{prop:sharp} are quasi-isometries: $T^{*2}T^2=T^*T$.

It is instructive to compare Proposition~\ref{prop:sharp} with Theorem~\ref{thm:main}. On $\Hl$, $\lambda\neq1$, the kernel condition forces all zeros of $B$ to coincide, whereas on the spaces of Proposition~\ref{prop:sharp} it holds for $z^mB_1$ with $B_1$ an \emph{arbitrary} finite Blaschke product. Hence the rigidity in Theorem~\ref{thm:main} is not a property of Blaschke products alone; it reflects the interaction between the zeros of $B$ and the precise form of the reproducing kernel.

\subsection{Questions}
Proposition~\ref{prop:sharp} suggests that, in general, the kernel condition for $M_B$ constrains only the tail of the weight sequence beyond the order of the zero of $B$ at the origin.

\begin{question}\label{q:tail}
Let $H^2(\beta)$ satisfy \textup{(P)}, and let $B=z^mB_1$ with $B_1(0)\neq0$ and $B_1$ nonconstant. If $M_B$ satisfies \eqref{eq:KC}, must there be $q>0$ and $C>0$ such that $\omega_n=C(q)_{n-m}/(n-m)!$ for all $n\ge m$? If, in addition, $q\neq1$, must $B_1$ have a single distinct zero?
\end{question}

For $B=z\varphi_a$ the question can be answered completely; in this case $q=1$.

\begin{proposition}\label{prop:zphi}
Let $H^2(\beta)$ satisfy \textup{(P)} and let $a\in\D\setminus\{0\}$. Then $M_{z\varphi_a}$ satisfies \eqref{eq:KC} if and only if $\omega_n$ is constant for $n\ge1$, that is, $\beta_1=\beta_2=\beta_3=\cdots$.
\end{proposition}

\begin{proof}
Sufficiency follows from Proposition~\ref{prop:sharp} with $m=1$ and $B_1=\varphi_a$, after multiplying the norm by a constant, which does not affect \eqref{eq:KC}.

For necessity, replace $z\varphi_a$ by $z\psi$ with $\psi=(z-a)/(1-\bar az)$, write $b=\bar a$ and $s=|a|^2\in(0,1)$, and put $\Delta_n=\omega_n-\omega_{n-1}$ and $E_n=n\omega_n-(n-1)\omega_{n-1}$. By Lemma~\ref{lem:division}, $\cW=\spn\{1,K_a\}$ and $\cV_2=\spn\{1,z,K_a,K^{(1)}_a\}$.

\textbf{Step 1.} \emph{The test vector $1$.} By \eqref{eq:KC}, $z\psi\in\cV_2$. Multiplying by $1-bz$,
\[
z(z-a)=(1-bz)\bigl(e_0+e_1z+e_2K_a+e_3K^{(1)}_a\bigr)
\]
for some constants $e_0,\dots,e_3$. If $e_2=e_3=0$, comparing coefficients of $1$, $z$, $z^2$ gives $e_0=0$, $e_1=-a$, and $-be_1=1$, so $|a|^2=1$, which is impossible. For $n\ge3$ the coefficient of $z^n$ gives $0=e_2b^n\Delta_n+e_3b^{n-1}E_n$. If $e_3=0$, then $e_2\neq0$ and $\Delta_n=0$ for $n\ge3$, so $\omega_n=\omega_2$ for all $n\ge2$. If $e_3\neq0$, put $\kappa=e_2b/e_3$. Then $(n+\kappa)\omega_n=(n-1+\kappa)\omega_{n-1}$ for $n\ge3$, so $(n+\kappa)\omega_n=C$ for $n\ge2$. Here $C\neq0$ because the $\omega_n$ are positive, so $\omega_n=C/(n+\kappa)$ for $n\ge2$.

\textbf{Step 2.} \emph{The test vector $K_a$.} By \eqref{eq:KC}, $z\psi K_a\in\cV_2$, so
\[
z(z-a)K_a=(1-bz)\bigl(e_0'+e_1'z+xK_a+yK^{(1)}_a\bigr).
\]
For $n\ge3$, comparing coefficients of $z^n$ and dividing by $b^{n-2}$ gives
\begin{equation}\label{eq:step2}
\omega_{n-2}-s\,\omega_{n-1}=X\Delta_n+YE_n,\qquad X=xb^2,\ Y=yb.
\end{equation}
Suppose first $\omega_n=C/(n+\kappa)$ for $n\ge2$. For $n\ge4$ put $t=n+\kappa$. Then $\Delta_n=-C/(t(t-1))$ and $E_n=C\kappa/(t(t-1))$. Multiplying \eqref{eq:step2} by $t(t-1)(t-2)/C$ gives
\[
(1-s)t^2+(2s-1)t=(Y\kappa-X)(t-2)
\]
for infinitely many values of $t$. This is a polynomial identity, and its $t^2$ coefficient gives $1-s=0$, which is impossible. Hence $\omega_n=\omega_*$ for all $n\ge2$, for some constant $\omega_*>0$. Then \eqref{eq:step2} at $n=4$ reads $(1-s)\omega_*=Y\omega_*$, so $Y=1-s$. At $n=3$ it reads $\omega_1-s\omega_*=Y\omega_*=(1-s)\omega_*$, so $\omega_1=\omega_*$. This completes the proof.
\end{proof}

An answer to Question~\ref{q:tail} would clarify to what extent the kernel condition determines the tail of the kernel sequence, and how the zeros of $B_1$ depend on the parameter $q$.

\begin{question}
Is there an analogue of Theorem~\ref{thm:main} for the doubly commuting pair formed by $M_{B_1(z_1)}$ and $M_{B_2(z_2)}$ on the spaces of the bidisc with kernel
\[(1-\bar w_1z_1)^{-\lambda_1}(1-\bar w_2z_2)^{-\lambda_2},\] in the spirit of the Wold-type decompositions for doubly commuting near-isometries in \cite{LPS22}?
\end{question}

For product kernels and symbols depending on separate variables, the joint wandering subspace is a tensor product, and one expects the one-variable argument to apply in each variable. The more interesting case is that of symbols $B(z_1,z_2)$ that do not split, such as rational inner functions on the bidisc. There the reflected zeros lie on analytic varieties rather than at isolated points, and the residue at a point would have to be replaced by a residue along a hypersurface.

\subsection*{Acknowledgements}
The author used Claude (Anthropic, model Claude Opus 5.5) during the preparation of this manuscript: to search for and check related literature and bibliographic data, and to write computer-algebra and numerical scripts used to check the computations in Theorem~\ref{thm:deg1} and Propositions~\ref{prop:sharp} and~\ref{prop:zphi}, and the conclusion of Theorem~\ref{thm:main} in examples. All mathematical content, including every statement and proof, was checked by the author, who takes full responsibility for the paper.

\end{document}